\documentclass[11pt,a4paper]{article}
\usepackage{amsmath}
\usepackage{amssymb}
\usepackage{amsthm}
\usepackage{indentfirst}
\usepackage{cite}
\usepackage{xcolor}
\usepackage{needspace}
\usepackage{hyperref}
\hypersetup{colorlinks=true,linktoc=all,linkcolor=black,citecolor=blue,urlcolor=black,pdftitle={The asymptotic diagonal Ramsey number of fans},pdfauthor={Shaonan Mi and Ye Wang}}
\allowdisplaybreaks
\newtheorem{theorem}{Theorem}[section]
\newtheorem{lemma}[theorem]{Lemma}

\newtheorem{claim}[theorem]{Claim}

\AddToHook{env/subclaim/before}{\Needspace{5\baselineskip}}
\theoremstyle{definition}

\theoremstyle{remark}

\title{The asymptotic diagonal Ramsey number of fans}
\author{}
\date{}

\begin{document}
\author{
Shaonan Mi,\footnote{College of Mathematical Sciences, Harbin Engineering University, Harbin 150001, China. Email: {\tt mishaonan@hrbeu.edu.cn}.}
\;\;\;\; Ye Wang\footnote{Corresponding author. College of Mathematical Sciences, Harbin Engineering University, Harbin 150001, China. Email: {\tt ywang@hrbeu.edu.cn}. Supported in part by NSFC (No.\ 12471323).}
}
	
\maketitle
\begin{abstract}
Let $F_n$ be the fan consisting of $n$ triangles sharing
a single vertex.
We prove that $r(F_n)\le\lceil(3+\sqrt{3})n\rceil$
for all sufficiently large $n$, matching the lower bound
of DeBiasio and Wimbish up to an additive constant.
\end{abstract}
	
\section{Introduction}\label{sec:intro}
For a graph $G$, the diagonal Ramsey number $r(G)$ is the least integer $N$ such that every red--blue edge-coloring of $K_N$ contains a monochromatic copy of $G$.
The fan $F_n=K_1+nK_2$ consists of $n$ triangles sharing exactly one common vertex, with all other vertices distinct.

Fans can be compared with two other graph families
built from triangles.
Let $nK_3$ denote the disjoint union of $n$ triangles,
and let $B_n=K_2+nK_1$ be the book consisting of
$n$ triangles sharing a common edge, with all remaining vertices distinct.
Thus $nK_3$, $F_n$ and $B_n$ correspond to three ways
of assembling triangles: keeping them disjoint, joining them at a vertex, or joining them along an edge.

Burr, Erd\H{o}s and Spencer~\cite{BES75} proved that
$r(nK_3)=5n$ for every $n\ge2$.
For books, Rousseau and Sheehan~\cite{RS78} proved that
$r(B_n)\le4n+2$ for every $n\ge1$,
with equality for infinitely many values of $n$.
These results provide natural points of comparison
for the asymptotic behavior of $r(F_n)$.
For fans, the main question is to determine the leading constant in the linear growth of $r(F_n)$.
The first general bounds for $r(F_n)$ follow from Li and Rousseau~\cite{LR96}.
\begin{theorem}[Li and Rousseau {\cite{LR96}}]\label{thm:LR}
For every integer $n\ge2$,
\[
4n+1\le r(F_n)\le8n-2.
\]
\end{theorem}

Lin and Li~\cite{LL09} reduced the upper bound to $6n$ for $n\ge2$, while Zhang, Broersma and Chen~\cite{ZBC15} raised the lower bound to $4n+2$ for $n\ge4$.
Chen, Yu and Zhao~\cite{CYZ21} later improved the leading constants in both bounds, proving the following.
	
\begin{theorem}[Chen, Yu and Zhao {\cite{CYZ21}}]\label{thm:CYZ}
For every integer $n\ge1$,
\[
\frac92 n-5\le r(F_n)\le\frac{11}{2}n+6.
\]
\end{theorem}
	
Dvo\v r\'ak and Metrebian~\cite{DM23} refined the upper-bound methods to obtain the following estimate.
	
\begin{theorem}[Dvo\v r\'ak and Metrebian {\cite{DM23}}]\label{thm:DM}
For every integer $n\ge1$,
\[
r(F_n)\le\frac{31}{6}n+15.
\]
\end{theorem}
	
A further refinement of the lower bound, due to Zhang and Chen~\cite{ZC26}, gives $r(F_n)\ge\lceil9n/2\rceil$ for $n\ge4$.
Meanwhile, DeBiasio and Wimbish~\cite{DW26} obtained the best previously known asymptotic bounds, deriving the lower bound from their results on star--fan Ramsey numbers.
	
\begin{theorem}[DeBiasio and Wimbish {\cite{DW26}}]\label{thm:DW}
For all $\varepsilon>0$ and all $n\ge 384/\varepsilon^2$,
\[
(3+\sqrt3)n-8<r(F_n)\le(5+\varepsilon)n.
\]
\end{theorem}
	
{\emergencystretch=1em In this paper, we prove an upper bound matching the lower bound of DeBiasio and \mbox{Wimbish}~\cite{DW26} up to an additive constant.\par}
	
\begin{theorem}\label{thm:main}
For all sufficiently large $n$,
\[
r(F_n)\le\lceil(3+\sqrt3)n\rceil.
\]
Consequently,
\[
r(F_n)=(3+\sqrt3)n+O(1).
\]
\end{theorem}

Our proof combines the Gallai--Edmonds decomposition with covering estimates for mono\-chromatic multipartite subgraphs.
We first obtain two disjoint sets from the blue neighborhoods of two vertices.
In each set, choosing one vertex from each small blue component gives a red clique.
We use the two cliques to find a vertex of red degree at most $2n$ and then count the remaining vertices.
Section~\ref{sec:prelim} collects the notation and preliminary results.
We prove Theorem~\ref{thm:main} in Section~\ref{sec:main-proof}.
	
\section{Preliminaries}\label{sec:prelim}
\subsection{Notation and matching results}\label{sec:notation}
	
For a graph $G$, we write $|G|$ for its number of vertices.
For $U\subseteq V(G)$, let $G[U]$ denote the subgraph of $G$
induced by $U$, and write $G-U=G[V(G)\setminus U]$.
For $v\in V(G)$, we write $G-v$ for $G-\{v\}$.

Given a red--blue edge-coloring of $G$,
let $R[U]$ and $B[U]$ denote the spanning subgraphs of $G[U]$
formed by the red and blue edges, respectively.
For $v\in V(G)$, write $N_R(v)$ and $N_B(v)$ for the red and blue neighborhoods of $v$, and $d_R(v)$ and $d_B(v)$ for the corresponding degrees.
For $U\subseteq V(G)$, let $d_R(v,U)=|N_R(v)\cap U|$ and $d_B(v,U)=|N_B(v)\cap U|$.
For disjoint vertex sets $X$ and $Y$, let $e_R(X,Y)$ and $e_B(X,Y)$ denote the numbers of red and blue edges between $X$ and $Y$, respectively.

For a matching $M$, we write $|M|$ for the number of edges
in $M$.
The matching number $\nu(G)$ is the maximum size of a
matching in $G$.
A vertex cover of $G$ is a set of vertices containing at
least one endpoint of every edge of $G$.
A nonempty graph $G$ is factor-critical if $G-v$ has a
perfect matching for every $v\in V(G)$.
	
We use K\"onig's theorem and a form of the Gallai--Edmonds structure theorem, stated as in Diestel~\cite{Diestel05}.
	
\begin{theorem}[K\"onig; see {\cite[Theorem 2.1.1]{Diestel05}}]
\label{thm:konig}
In a bipartite graph $G$, the minimum size of a vertex cover equals $\nu(G)$.
\end{theorem}
	
\begin{theorem}[Gallai--Edmonds decomposition; see {\cite[Theorem 2.2.3]{Diestel05}}]\label{thm:factorcritical}
Every graph $G$ has a set $A\subseteq V(G)$ with the following properties.
\begin{enumerate}
\renewcommand{\labelenumi}{(\roman{enumi})}
\item There is a matching between $A$ and $V(G)\setminus A$ that covers $A$ and has at most one endpoint in each component of $G-A$.
\item Every component of $G-A$ is factor-critical.
\end{enumerate}
\end{theorem}
	
We record some consequences of Theorem~\ref{thm:factorcritical}
that will be used later.
Fix a set $A$ as in Theorem~\ref{thm:factorcritical}, and let $t$ be the number of components of $G-A$.
By (i), there is a matching covering $A$ that joins $A$ to $|A|$ distinct components of $G-A$.
By (ii), this matching can be extended to cover all but one vertex in each of the remaining $t-|A|$ components and all vertices in the components matched to $A$.

Since every component of $G-A$ has an odd number of vertices, any matching leaves at least $t-|A|$ vertices uncovered. Hence the extended matching is maximum, and
\begin{equation}\label{eq:deficiency}
|G|-2\nu(G)=t-|A|,\qquad |A|\le\nu(G).
\end{equation}
Moreover, the vertices left uncovered by any maximum matching of $G$ lie in distinct components of $G-A$.
	
\subsection{Structural estimates}\label{sec:results} \label{sec:normalisation}

Fix $c>0$ and let $n$ tend to infinity along a sequence of positive integers.
For each $n$, consider a red--blue edge-coloring of $K_{\lceil cn\rceil}$.
Throughout this subsection, we assume that $n$ is sufficiently large.
All definitions, statements and proofs remain valid
after interchanging red and blue.

Since all the normalized quantities below are bounded,
we may take further subsequences as needed to ensure
that the relevant limits exist.

In $K_{\lceil cn\rceil}$, let $v_n$ be a vertex, $X_n$ and $Y_n$ vertex sets, $M_n$ a matching, and $H_n$ a subgraph.
Write $v=(v_n)$, $X=(X_n)$, $Y=(Y_n)$, $M=(M_n)$ and $H=(H_n)$.
We define
\[
\|X\|=\lim_{n\to\infty}\frac{|X_n|}{n},
\qquad
\|M\|=\lim_{n\to\infty}\frac{|M_n|}{n},
\qquad
\bar\nu(H)=\lim_{n\to\infty}\frac{\nu(H_n)}{n}.
\]
For red degrees, write
\[
\bar d_R(v,X)
=\lim_{n\to\infty}\frac{d_R(v_n,X_n)}{n}
=\|N_R(v)\cap X\|,
\qquad
\bar d_R(v)=\|N_R(v)\|.
\]
If $X_n\cap Y_n=\varnothing$ for every $n$, write
\[
\bar e_R(X,Y)
=\lim_{n\to\infty}\frac{e_R(X_n,Y_n)}{n^2}.
\]

For $S,W\subseteq V(K_{\lceil cn\rceil})$,
consider the following two conditions in red.
\begin{enumerate}
\renewcommand{\theenumi}{C\arabic{enumi}}
\renewcommand{\labelenumi}{(\theenumi)}
\item\label{cond:parts}
$S$ can be partitioned into parts of size at most $\lceil\sqrt n\rceil$ such that all edges between distinct parts are red.
\item\label{cond:extension}
$S\subseteq W$, and all edges between $S$ and $W\setminus S$ are red.
\end{enumerate}
Fix a partition of $S$ as in \eqref{cond:parts}. We allow $S=\varnothing$.

We investigate the structure of the red neighborhood of a vertex $v\in S$ under conditions~\eqref{cond:parts} and~\eqref{cond:extension}.
	
\begin{lemma}\label{lem:local-matching-covering}
Consider a red--blue edge-coloring of $K_{\lceil cn\rceil}$
with no monochromatic $F_n$.
Let $(S,W)$ be a pair of vertex sets satisfying \eqref{cond:parts}--\eqref{cond:extension} in red.
Fix $v\in S$ and choose $A\subseteq N_R(v)$ as in Theorem~\ref{thm:factorcritical} with $G=R[N_R(v)]$.

\begin{enumerate}
\renewcommand{\labelenumi}{(\roman{enumi})}
\item If $d_R(v,S\setminus A)\le\lceil\sqrt n\rceil$,
then $d_R(v,S)+|M|\le n+\lceil\sqrt n\rceil-1$ for every red matching $M$ in $N_R(v)\setminus S$.

\item If $d_R(v,S\setminus A)>\lceil\sqrt n\rceil$,
then there is a set $Q_v\subseteq W\cup N_R(v)$ containing $v$ with $|Q_v|\le2n-|W|+2\lceil\sqrt n\rceil$ such that $B_v=N_R(v)\setminus(W\cup Q_v)$ is a blue clique and all edges between $B_v$ and $W\setminus Q_v$ are blue.
\end{enumerate}
\end{lemma}

\begin{proof}
Let $H=R[N_R(v)]$.
Since a matching of size $n$ in $H$ would form a red
$F_n$ centered at $v$, we have $\nu(H)\le n-1$.
Let $t$ be the number of components of $H-A$.
By Theorem~\ref{thm:factorcritical} and~\eqref{eq:deficiency},
every component of $H-A$ has an odd number of vertices and
$t=|H|-2\nu(H)+|A|$.

For (i), let $M$ be a red matching in $N_R(v)\setminus S$.
At most $|A\setminus S|$ edges of $M$ are incident with vertices of $A$.
The remaining edges are within the components of $H-A$.
Since each component has an odd number of vertices,
\[
|M|\le |A\setminus S|+\frac{|H|-|A|-t}{2}
=\nu(H)-|A\cap S|.
\]
As $A\subseteq N_R(v)$, we have $d_R(v,S)=|A\cap S|+d_R(v,S\setminus A)$. Hence
\[
d_R(v,S)+|M|
\le \nu(H)+d_R(v,S\setminus A)
\le n-1+\lceil\sqrt n\rceil.
\]

For (ii), since $d_R(v,S\setminus A)>\lceil\sqrt n\rceil$
and each part of $S$ has size at most $\lceil\sqrt n\rceil$,
we can choose $x,y\in N_R(v)\cap(S\setminus A)$ in distinct parts of $S$.
By \eqref{cond:parts}--\eqref{cond:extension}, the edge $xy$ is red and every other vertex of $(W\cap N_R(v))\setminus A$ is joined in red to at least one of $x$ and $y$.
Thus, all vertices of $(W\cap N_R(v))\setminus A$ are in a single component $C$ of $H-A$.

Let $E_v=N_R(v)\setminus W$.
Choose one vertex from each component of $H-A$
other than $C$ to form a set $B_v\subseteq E_v$.
Set
\[
Q_v=(W\setminus V(C))\cup(E_v\setminus B_v).
\]
Then $v\in Q_v$, $B_v=N_R(v)\setminus(W\cup Q_v)$ and $W\setminus Q_v=W\cap V(C)$.
Since all edges between distinct components of $H-A$ are blue, $B_v$ is a blue clique and all edges between $B_v$ and $W\setminus Q_v$ are blue.
By \eqref{cond:parts}--\eqref{cond:extension}, $|W\setminus N_R(v)|\le\lceil\sqrt n\rceil$.
Since $W\setminus V(C)=(W\setminus N_R(v))\cup(A\cap W)$, we have
\[
|W\setminus V(C)|\le |A|+\lceil\sqrt n\rceil
\quad\text{and}\quad
|E_v|\le d_R(v)-|W|+\lceil\sqrt n\rceil.
\]
Moreover, $|B_v|=t-1\ge d_R(v)-2n+|A|$.
Hence
\[
|Q_v|=|W\setminus V(C)|+|E_v|-|B_v|
\le 2n-|W|+2\lceil\sqrt n\rceil.\qedhere
\]
\end{proof}

We next establish a degree bound using a vertex cover.

\begin{lemma}\label{lem:external-neighbors}
In a red--blue edge-coloring of $K_{\lceil cn\rceil}$,
let $W$ and $Y$ be disjoint vertex sets.
Let $S\subseteq W$ and fix $v\in S$.
Suppose that there is a set $Q_v\subseteq W\cup N_R(v)$ with $|Q_v|\le 2n-|W|+2\lceil\sqrt n\rceil$
such that $B_v=N_R(v)\setminus(W\cup Q_v)$ is a blue clique and all edges between $B_v$ and $W\setminus Q_v$ are blue.
Then the following statements hold.

\begin{enumerate}
\renewcommand{\labelenumi}{(\roman{enumi})}
\item If $Y$ satisfies \eqref{cond:parts} in red, then
$\bar d_R(v,Y)+\|Q_v\cap S\|\le 2-\|W\|.$
\item If there is a fixed $\eta>0$ such that
$d_R(y,W)\ge (2-\|W\|+\eta)n$ for every $y\in Y$,
then $Y\cap N_R(v)\subseteq Q_v$ and
$\bar d_R(v,Y)+\|Q_v\cap S\|\le 2-\|W\|.$
\end{enumerate}
\end{lemma}

\begin{proof}
Since $Y\cap W=\varnothing$, we have
$(Y\cap N_R(v))\setminus Q_v=Y\cap B_v$.
Moreover, since $Y\cap S=\varnothing$,
\begin{equation}\label{eq:external-neighbor-bound}
d_R(v,Y)+|Q_v\cap S|
\le |Q_v|+|Y\cap B_v|
\le 2n-|W|+2\lceil\sqrt n\rceil+|Y\cap B_v|.
\end{equation}

For (i), since $B_v$ is a blue clique and $Y$
satisfies \eqref{cond:parts} in red, there are no two vertices
of $Y\cap B_v$ in distinct parts of $Y$.
Hence $|Y\cap B_v|\le\lceil\sqrt n\rceil$.

For (ii), all edges between $B_v$ and
$W\setminus Q_v$ are blue, and then for every $z\in B_v$,
\[
d_R(z,W)\le |Q_v|
\le 2n-|W|+2\lceil\sqrt n\rceil
=(2-\|W\|+o(1))n.
\]
Thus $Y\cap B_v=\varnothing$ and
$Y\cap N_R(v)\subseteq Q_v$.

In both cases, $|Y\cap B_v|=o(n)$.
Dividing~\eqref{eq:external-neighbor-bound} by $n$
and taking limits completes the proof.
\end{proof}

We next use the Gallai--Edmonds decomposition to construct a pair $(S,W)$ satisfying \eqref{cond:parts}--\eqref{cond:extension} in red and obtain a lower bound on $\|S\|+\|W\|$.

\begin{lemma}\label{lem:decomposition-output}
In a red--blue edge-coloring of $K_{\lceil cn\rceil}$,
let $U$ be a vertex set.
Choose $A\subseteq U$ as in Theorem~\ref{thm:factorcritical}
with $G=B[U]$.
Let $W=U\setminus A$ and let $S$ be the union of the vertex sets of the components of $G-A$ with at most $\lceil\sqrt n\rceil$ vertices.
Then $(S,W)$ satisfies
\eqref{cond:parts}--\eqref{cond:extension} in red and
\[
\|S\|+\|W\|\ge 2(\|U\|-\bar\nu(G)).
\]
Moreover, $d_B(z,U)\le\nu(G)+\lceil\sqrt n\rceil$ for every $z\in S$.
For every maximum matching of $G$, the unmatched vertices form a red clique with $O(\sqrt n)$ vertices outside $S$.
\end{lemma}

\begin{proof}
Since the components of $G-A$ with at most $\lceil\sqrt n\rceil$
vertices partition $S$,
all edges between distinct components are red. 
Then $(S,W)$ satisfies \eqref{cond:parts}--\eqref{cond:extension} in red.

Let $t$ be the number of components of $G-A$
and let $k$ be the number of components of $G-A$
with more than $\lceil\sqrt n\rceil$ vertices.
By~\eqref{eq:deficiency},
\[
|S|\ge t-k=|U|-2\nu(G)+|A|-k.
\]
Since $|W|=|U|-|A|$, we have
\[
|S|+|W|\ge 2(|U|-\nu(G))-k.
\]
As $k\le |U|/(\lceil\sqrt n\rceil+1)=O(\sqrt n)$,
dividing by $n$ and taking limits yields the desired bound.

For every $z\in S$, all blue neighbors of $z$ in $U$ belong to $A$ or to the component of $G-A$ containing $z$.
By~\eqref{eq:deficiency},
\[
d_B(z,U)\le |A|+\lceil\sqrt n\rceil
\le\nu(G)+\lceil\sqrt n\rceil.
\]

As noted after~\eqref{eq:deficiency}, the vertices left uncovered by any maximum matching of $G$ lie in distinct components of $G-A$.
These vertices form a red clique, and at most $k=O(\sqrt n)$ of them lie outside $S$.
\end{proof}

\begin{lemma}\label{cor:neighborhood-alternatives}
In a red--blue edge-coloring of $K_{\lceil cn\rceil}$
with no monochromatic $F_n$, let $u$ be a vertex.
Choose $A\subseteq N_B(u)$ as in
Theorem~\ref{thm:factorcritical} with $G=B[N_B(u)]$.
Let $W=N_B(u)\setminus A$, and let $S$ be the union
of the vertex sets of the components of $G-A$
with at most $\lceil\sqrt n\rceil$ vertices.
Write $d=\|N_B(u)\|$, $s=\|S\|$, and $w=\|W\|$.
The following statements hold.
\begin{enumerate}
\renewcommand{\labelenumi}{(\roman{enumi})}
\item $s+w\ge 2d-2$. In particular, $s\ge d-2$ and $d-1\le w\le d$.
\item If $w>2$, then $W\setminus S$ contains a blue clique $U$ with $\|U\|\ge2d-4$.
\end{enumerate}
\end{lemma}

\begin{proof}
Since there is no blue $F_n$ centered at $u$,
we have $\nu(G)\le n-1$ and hence $\bar\nu(G)\le1$.
Applying Lemma~\ref{lem:decomposition-output} with $U=N_B(u)$, 
we obtain that $(S,W)$ satisfies
\eqref{cond:parts}--\eqref{cond:extension} in red and
\[
s+w\ge 2(d-\bar\nu(G))\ge 2d-2.
\]
Since $s\le w\le d$, it follows that $s\ge d-2$ and $w\ge d-1$.

For (ii), suppose $w>2$.
By~(i), $s\ge d-2\ge w-2>0$, so we may fix $v\in S$.
Since $2n-|W|+2\lceil\sqrt n\rceil<0$
for all sufficiently large $n$,
case~(ii) of Lemma~\ref{lem:local-matching-covering} is impossible.
Let $T=W\setminus S$ and let $M$ be a maximum matching
in $R[T]$.
Since $T\subseteq N_R(v)\setminus S$ by~\eqref{cond:extension},
it follows from~\eqref{cond:parts} and Lemma~\ref{lem:local-matching-covering}(i) that
\[
|S|-\lceil\sqrt n\rceil+|M|
\le d_R(v,S)+|M|
\le n+\lceil\sqrt n\rceil-1.
\]
Dividing by $n$ and taking limits, we obtain $s+\|M\|\le1$.

By the maximality of $M$, the set $U=T\setminus V(M)$ forms a blue clique. Hence, by~(i),
\[
\|U\|=w-s-2\|M\|
\ge w+s-2\ge2d-4.\qedhere
\]
\end{proof}

We conclude this subsection with a lemma that combines
the covering estimates for the two colors.

\begin{lemma}\label{lem:reflection-output}
Consider a red--blue edge-coloring of a complete bipartite
graph with vertex classes $S_R$ and $S_B$.
Let $a,b$ be nonnegative integers.
Suppose that the red edges between $S_R$ and $N_R(x)$ are covered by a set $Q_x$ of at most $a$ vertices for every $x\in S_R$.

\begin{enumerate}
\renewcommand{\labelenumi}{(\roman{enumi})}
\item Let $xy$ be a red edge with $x\in S_R$ and $y\in S_B$.
Suppose that $|S_R|>a+b$ and $d_R(x)+d_R(y)>a+b$.
If the blue edges between $S_B$ and $N_B(y)$ can be covered by at most $b$ vertices, then $y\in Q_x$.

\item If the blue edges between $S_B$ and $N_B(y)$ can be covered by at most $b$ vertices for every $y\in S_B$, 
then $\min\{|S_R|,|S_B|\}\le a+b$.
\end{enumerate}
\end{lemma}

\begin{proof}
For (i), suppose that $y\notin Q_x$.
By the choice of $Q_x$, we have $N_R(y)\subseteq Q_x$ and hence $d_R(y)\le a$.
Let $P$ be a set of at most $b$ vertices covering all blue edges between $S_B$ and $N_B(y)$.

Since $|S_R|>a+b$, choose $z\in S_R\setminus(Q_x\cup P)$.
All edges between $z$ and $N_R(x)\setminus Q_x$ are blue.
In particular, $z\in N_B(y)$.
Since $z\notin P$, we have $N_R(x)\setminus Q_x\subseteq P$.
Thus
\[
d_R(x)+d_R(y)
=|N_R(x)\cup N_R(y)|
\le |Q_x|+|P|\le a+b,
\]
a contradiction.

For (ii), suppose that $|S_R|>a+b$ and $|S_B|>a+b$.
Since
\[
e_R(S_R,S_B)+e_B(S_R,S_B)=|S_R||S_B|>(a+b)\max\{|S_R|,|S_B|\}\ge a|S_R|+b|S_B|,
\]
there exists either a vertex $u\in S_R$ with $d_R(u,S_B)>a$ or a vertex $v\in S_B$ with $d_B(v,S_R)>b$.
By symmetry, assume that $d_B(v,S_R)>b$.
Let $P$ be a set of at most $b$ vertices covering all blue edges between $S_B$ and $N_B(v)$.
Set $X=N_B(v)\setminus P$ and $Y=S_B\setminus P$.
By the choice of $P$, all edges between $X$ and $Y$ are red.
Since $|X|\ge d_B(v,S_R)-b>0$, choose $x\in X$.
As $|Y|\ge |S_B|-b>a\ge |Q_x|$, choose $y\in Y\setminus Q_x$.
Then $xy$ is red and
\[
d_R(x)+d_R(y)\ge |Y|+|X|\ge |S_B|+d_B(v,S_R)-|P|>a+b.
\]
By (i), $y\in Q_x$, a contradiction.
\end{proof}
	
\subsection{Covering estimates}\label{sec:covering}

Throughout this subsection, we use the notation and conventions
of Section~\ref{sec:results}.
Both lemmas below also hold with the colors interchanged.

\begin{lemma}\label{b:steps}
Consider a red--blue edge-coloring of $K_{\lceil cn\rceil}$
with no monochromatic $F_n$.
Let $(S,W)$ be a pair of vertex sets satisfying \eqref{cond:parts}--\eqref{cond:extension} in red,
and let $\varnothing\ne X\subseteq S$.
For each $v\in X$, choose $A_v\subseteq N_R(v)$ as in Theorem~\ref{thm:factorcritical} with $G=R[N_R(v)]$.
Suppose that $d_R(v,S\setminus A_v)>\lceil\sqrt n\rceil$ for every $v\in X$ and that $\min_{v\in X}d_R(v)\ge(2+h-o(1))n$
for some fixed $h>0$.
For each $v\in X$, fix a set $Q_v$ given by Lemma~\ref{lem:local-matching-covering}(ii).
Choose $u_1\in X$ and set $X_1=X\cap Q_{u_1}$.
For $i\ge2$, choose $u_i\in X\setminus\bigcup_{j<i}X_j$ and set
\[
X_i=Q_{u_i}\cap\big(X\setminus\bigcup_{j<i}X_j\big).
\]
The process terminates with $X=X_1\cup\cdots\cup X_m$
for some $m\le2c/h$.

\begin{enumerate}
\renewcommand{\labelenumi}{(\roman{enumi})}
\item Let $B_i=N_R(u_i)\setminus(W\cup Q_{u_i})$ for $1\le i\le m$, and let $F=\bigcup_{i=1}^m B_i$.
Then $B_1,\ldots,B_m$ are pairwise disjoint blue cliques,  
and $|F|\ge |X|+mhn-o(n)$.
Moreover,
\[
|X|-|X_m|+(m-1)hn+|V(M)|\le2n+o(n)
\]
for every blue matching $M$ in $N_B(u_m)\setminus F$.

\item The vertices $u_1,\ldots,u_m$ can be chosen
so that
\[
\sum_{v\in X}|Q_v\setminus W|
\le |X|\Big(2n-|W|+2\lceil\sqrt n\rceil
-\frac{|X|}{m}\Big).
\]
\end{enumerate}
\end{lemma}

\begin{proof}
We first prove that $m\le2c/h$ and establish (i). 
By Lemma~\ref{lem:local-matching-covering}(ii),
each $B_i$ is a blue clique and all edges between
$B_i$ and $W\setminus Q_{u_i}$ are blue.
For $i<j$, by the choice of $u_j$, we have
\[
u_j\in X\setminus\bigcup_{k<j}X_k
=X\setminus\bigcup_{k<j}Q_{u_k}
\subseteq W\setminus Q_{u_i}.
\]
Thus $B_i\subseteq N_B(u_j)$.
Since $B_j\subseteq N_R(u_j)$,
we have $B_i\cap B_j=\varnothing$.
Since $X_i\subseteq Q_{u_i}\cap W$, we have
\[
\begin{aligned}
|B_i|&\ge d_R(u_i)-|W\cup Q_{u_i}|
\ge d_R(u_i)-|W|-|Q_{u_i}|+|X_i|\\
&\ge d_R(u_i)-2n-2\lceil\sqrt n\rceil+|X_i|
\ge |X_i|+hn-o(n).
\end{aligned}
\]
In particular, $|B_i|\ge hn/2$ for all $i$ and all sufficiently large $n$.
Since the sets $B_1,\ldots,B_m$ are pairwise disjoint and $F\cap W=\varnothing$ with $W\ne\varnothing$, we have $mhn/2\le |F|\le\lceil cn\rceil-1<cn$, so $m\le2c/h$.
Since $X_1,\ldots,X_m$ form a partition of $X$,
we obtain $|F|\ge |X|+mhn-o(n)$.

For $i<m$, choose a maximum matching in each $B_i$.
Together with $M$, these matchings form a blue matching
in $N_B(u_m)$.
Since there is no blue $F_n$ centered at $u_m$, we have
\[
2n-2\ge \sum_{i=1}^{m-1}(|B_i|-1)+|V(M)|
\ge |X|-|X_m|+(m-1)hn+|V(M)|-o(n).
\]

For (ii), at each step choose an uncovered vertex $u_i\in X$ for which $|Q_{u_i}\setminus W|$ is maximum.
By the choice of $u_i$ and since $X_i\subseteq Q_{u_i}\cap W$,
we have
\[
|Q_v\setminus W|+|X_i|\le |Q_{u_i}|\le 2n-|W|+2\lceil\sqrt n\rceil
\]
for every $v\in X_i$.
Summing over all $v\in X_i$ and then over $i$, we obtain
\[
\sum_{v\in X}|Q_v\setminus W|+\sum_{i=1}^m|X_i|^2
\le |X|(2n-|W|+2\lceil\sqrt n\rceil).
\]
The result follows from the Cauchy--Schwarz inequality
$\sum_{i=1}^m|X_i|^2\ge |X|^2/m$.
\end{proof}

The next lemma concerns two disjoint pairs of vertex sets
satisfying \eqref{cond:parts}--\eqref{cond:extension}
in different colors.

\begin{lemma}\label{b:opposite}
Consider a red--blue edge-coloring of $K_{\lceil cn\rceil}$
with no monochromatic $F_n$.
Suppose that every red and blue degree is at most $(\beta+o(1))n$ for some fixed $\beta>0$.
Let $(S,W)$ and $(S',W')$ satisfy \eqref{cond:parts}--\eqref{cond:extension} in red and blue, respectively, with $W\cap W'=\varnothing$.
Write $s=\|S\|$, $w=\|W\|$, $s'=\|S'\|$ and $w'=\|W'\|$.
Suppose that $s>1$, $\min\{s+w,s'+w'\}>5-\beta$ and $s+w+s'+w'>3+\beta$.
Fix $v\in S$ and choose $A\subseteq N_R(v)$ as in Theorem~\ref{thm:factorcritical} with $G=R[N_R(v)]$.
Then $d_R(v,S\setminus A)>\lceil\sqrt n\rceil$.
Moreover, $N_R(v)\cap S'\subseteq Q_v$ for every set $Q_v$ satisfying the conclusion of Lemma~\ref{lem:local-matching-covering}(ii).
\end{lemma}

\begin{proof}
Since there is no red $F_n$ centered at $v$,
we have $|A|\le\nu(R[N_R(v)])\le n-1$
by~\eqref{eq:deficiency}.
Since $s>1$, it follows from~\eqref{cond:parts} that
\[
d_R(v,S\setminus A)\ge d_R(v,S)-|A|\ge |S|-\lceil\sqrt n\rceil-(n-1)>\lceil\sqrt n\rceil.
\]

We next show that $s'\le1$.
Suppose that $s'>1$.
Note that Lemma~\ref{lem:local-matching-covering}(ii) applies in red to every vertex of $S$ and in blue to every vertex of $S'$.
Consider the complete bipartite graph with vertex classes $S$ and $S'$.
Since $S'\cap W=\varnothing$, we have $(N_R(x)\cap S')\setminus Q_x\subseteq B_x$ for $x\in S$.
All edges between $S\setminus Q_x$ and $B_x$ are blue, so $Q_x\cap(S\cup S')$ covers the red edges between $S$ and $N_R(x)\cap S'$.
The analogous assertion holds in blue for $y\in S'$.
We may therefore apply Lemma~\ref{lem:reflection-output}(ii) with
$a=2n-|W|+2\lceil\sqrt n\rceil$ and
$b=2n-|W'|+2\lceil\sqrt n\rceil$ to obtain
\[
\min\{|S|,|S'|\}\le4n-|W|-|W'|+4\lceil\sqrt n\rceil.
\]
Dividing by $n$ and taking limits, we obtain
$w+w'+\min\{s,s'\}\le4$.
On the other hand,
\[
2(s+w+w')\ge(s+w)+(s+w+s'+w')
>(5-\beta)+(3+\beta)=8.
\]
Similarly, $s'+w'+w>4$.
Thus $w+w'+\min\{s,s'\}>4$, a contradiction.

Since $s'\le1$, we have $s+w+w'>2+\beta$.
Let $Q_v$ be any set satisfying the conclusion of
Lemma~\ref{lem:local-matching-covering}(ii).
By \eqref{cond:parts}--\eqref{cond:extension} in blue,
$d_B(y,W')\ge |W'|-\lceil\sqrt n\rceil$
for every $y\in S'$.
Since $S\cap W'=\varnothing$, we have
\[
\begin{aligned}
d_R(y,W)
&\ge d_R(y,S)=|S|-d_B(y,S)
\ge |S|+d_B(y,W')-d_B(y)\\
&\ge |S|+|W'|-\lceil\sqrt n\rceil-d_B(y)
\ge (s+w'-\beta-o(1))n.
\end{aligned}
\]
Since $s+w'-\beta>2-w$,
Lemma~\ref{lem:external-neighbors}(ii)
with $Y=S'$ implies $N_R(v)\cap S'\subseteq Q_v$.
\end{proof}

\section{Proof of Theorem~\ref{thm:main}}\label{sec:main-proof}

Throughout the proof, we use the notation, conventions and results
of Section~\ref{sec:prelim}.

\begin{proof}[Proof of Theorem~\ref{thm:main}]
Let $c=3+\sqrt3$ and $\alpha=c-4$.
Suppose that for infinitely many $n$ there is a red--blue edge-coloring of $K_{\lceil cn\rceil}$ with no monochromatic $F_n$.
Note that $73/100<\alpha=\sqrt3-1<3/4$.

By symmetry, we may assume that there is a vertex $u$
such that $d_B(u)\ge\max\{d_R(x),d_B(x)\}$ for every vertex $x$.
Write $\alpha_B=\bar d_B(u)-2$ and $\alpha_R=\bar d_R(u)-2$.
Since $d_R(x)+d_B(x)=\lceil cn\rceil-1$,
\begin{equation}\label{eq:degree-range}
 d_R(u)\le d_R(x),d_B(x)\le d_B(u)
 \qquad\text{for every vertex }x,
\end{equation}
and $\alpha_B+\alpha_R=\alpha$ and $\alpha_B\ge\alpha/2$.

Let $(S,W)$ satisfy \eqref{cond:parts}--\eqref{cond:extension} in red.
For each $v\in S$, choose $A_v\subseteq N_R(v)$ as in
Theorem~\ref{thm:factorcritical} with $G=R[N_R(v)]$.
In case~(i) of Lemma~\ref{lem:local-matching-covering}, $d_R(v,S\setminus A_v)\le\lceil\sqrt n\rceil$.
Since $d_R(v,S)\ge |S|-\lceil\sqrt n\rceil$, dividing the
inequality in part~(i) by $n$ and taking limits yields
\begin{equation}\label{eq:local-matching}
 \|S\|+\|M\|\le1
 \qquad\text{for every red matching }M\text{ in }N_R(v)\setminus S.
\end{equation}
In case~(ii) of Lemma~\ref{lem:local-matching-covering}, $d_R(v,S\setminus A_v)>\lceil\sqrt n\rceil$.
Fix a set $Q_v$ as in part~(ii).
Since all edges between $W\setminus Q_v$ and
$N_R(v)\setminus(W\cup Q_v)$ are blue, $Q_v$ covers all red
edges between $W$ and $N_R(v)\setminus W$. In particular,
\begin{equation}\label{eq:local-cover}
 |Q_v|\le2n-|W|+2\lceil\sqrt n\rceil,\qquad
 N_R(y)\cap W\subseteq Q_v
 \quad\text{for }y\in N_R(v)\setminus(W\cup Q_v).
\end{equation}
Thus $\|S\|>1$ rules out case~(i), and $\|W\|>2$ rules out case~(ii).
The same conclusions hold with the colors interchanged.

Apply Lemma~\ref{lem:decomposition-output} with $G=B[N_B(u)]$
to obtain a pair $(S_R,W_R)$ satisfying
\eqref{cond:parts}--\eqref{cond:extension} in red.
Interchanging the colors and taking $G=R[N_R(u)]$, we obtain
a pair $(S_B,W_B)$ satisfying the same conditions in blue.
Since $W_R\subseteq N_B(u)$ and $W_B\subseteq N_R(u)$,
we have $W_R\cap W_B=\varnothing$.
Write $s_R=\|S_R\|$, $w_R=\|W_R\|$,
$s_B=\|S_B\|$ and $w_B=\|W_B\|$.
Set $q=2-w_R$ and $q'=2-w_B$.
By Lemma~\ref{cor:neighborhood-alternatives}(i),
\begin{equation}\label{b:init}
s_R+w_R\ge2+2\alpha_B,\qquad
s_B+w_B\ge2+2\alpha_R.
\end{equation}
In particular, $s_R\ge\alpha_B$, $s_B\ge\alpha_R$,
$q\le1-\alpha_B$ and $q'\le1-\alpha_R$.
We also have $\alpha_B\le1$. Indeed, if $\alpha_B>1$, then
$s_R>1$ and $w_R=2-q>2$, ruling out both cases at every
vertex of $S_R$.

We first establish two estimates under the additional
assumption that $\alpha_R>0$, which will be used in
the proofs of Claims~\ref{clm:small-core}
and~\ref{clm:minimum}.
In this case $s_R\ge\alpha_B>0$ and $s_B\ge\alpha_R>0$. 
Let
\[
p=\lim_{n\to\infty}\frac{\max_{x\in S_R}d_R(x,S_B)}{n},
\qquad
p'=\lim_{n\to\infty}\frac{\max_{y\in S_B}d_B(y,S_R)}{n}.
\]
By \eqref{cond:parts}--\eqref{cond:extension} and~\eqref{eq:degree-range},
$d_R(x,S_B)\le d_B(u)-|W_R|+\lceil\sqrt n\rceil$ for $x\in S_R$
and $d_B(y,S_R)\le d_B(u)-|W_B|+\lceil\sqrt n\rceil$ for $y\in S_B$.
Counting blue edges between $S_R$ and $S_B$ from both sides,
we obtain
\[
|S_R|\bigl(|S_B|-\max_{x\in S_R}d_R(x,S_B)\bigr)
\le e_B(S_R,S_B)
\le |S_B|\max_{y\in S_B}d_B(y,S_R).
\]
Dividing the edge counts by $n^2$ and the degrees by $n$,
taking limits and using~\eqref{b:init}, we obtain
\begin{equation}\label{b:cross}
\begin{aligned}
s_R(s_B-p)&\le\bar e_B(S_R,S_B)\le s_Bp',\\
p&\le2+\alpha_B-w_R\le s_R-\alpha_B,\\
p'&\le2+\alpha_B-w_B\le s_B+\alpha_B-2\alpha_R.
\end{aligned}
\end{equation}
Let $t\ge1$ be a real number with $t\ge p'+\alpha_R$. 
Since
$(s_B-\alpha_R)(t-p'-\alpha_R)\ge0$ and~\eqref{b:cross},
we have
\[
s_B(t-p')\ge\alpha_R(s_B+t-p'-\alpha_R)
\ge\alpha_R(t-\alpha_B+\alpha_R).
\]
Dividing by $t$ and using $t\ge1$, $\alpha_B\ge\alpha_R>0$
and $7/10<\alpha=\alpha_B+\alpha_R<3/4$, we obtain
\begin{equation}\label{b:common}
\begin{aligned}
s_B(1-p'/t)
&\ge\alpha_R\left(1-\frac{\alpha_B-\alpha_R}{t}\right)
\ge\alpha_R(1-\alpha_B+\alpha_R)\\
&>2\left(\alpha_R-\frac14\right)^2
+\frac54\alpha_R-\frac18
\ge\frac54(\alpha-\alpha_B)-\frac18
>\frac{3-5\alpha_B}{4}.
\end{aligned}
\end{equation}

We now prove the following three claims.

\begin{claim}\label{clm:small-core}
$s_R>1$.
\end{claim}

\begin{proof}[Proof of Claim~\ref{clm:small-core}]
Suppose that $s_R\le1$. Set $T_1=W_R\setminus S_R$ and
$T_2=W_B\setminus S_B$. Let $M_1$ and $M_2$ be maximum matchings
in $R[T_1]$ and $B[T_2]$, respectively. For $i=1,2$, set
$V_i=T_i\setminus V(M_i)$ and $\mu_i=\|M_i\|$.
By maximality, $V_1$ is a blue clique and $V_2$ is a red clique.
Write $\lambda_1=1-s_R-\mu_1$ and $\lambda_2=1-s_B-\mu_2$.

Apply Lemma~\ref{lem:decomposition-output} to $R[T_1]$ and $B[T_2]$,
interchanging the colors for $R[T_1]$. We obtain pairs
$(K_1,Z_1)$ and $(K_2,Z_2)$ satisfying
\eqref{cond:parts}--\eqref{cond:extension} in blue and red,
respectively. Write $k_i=\|K_i\|$ and $z_i=\|Z_i\|$ for $i=1,2$.
By Lemma~\ref{lem:decomposition-output}, $|V_i\setminus K_i|=O(\sqrt n)$ and
$k_i+z_i\ge2(\|T_i\|-\mu_i)$. Since $\|V_i\|=\|T_i\|-2\mu_i$,
it follows from~\eqref{b:init} that
\begin{equation}\label{b:res1}
\begin{aligned}
 k_1&\ge\|V_1\|=s_R-q+2\lambda_1\ge2(\alpha_B+\lambda_1),
 & k_1+z_1&\ge2(1+\lambda_1-q),\\
 k_2&\ge\|V_2\|=s_B-q'+2\lambda_2\ge2(\alpha_R+\lambda_2),
 & k_2+z_2&\ge2(1+\lambda_2-q').
\end{aligned}
\end{equation}

\smallskip
\noindent\emph{Step 1. Bounds on $q$ and $\lambda_1$.}
We first prove that
\begin{equation}\label{eq:slack}
 0\le\max\{q,\lambda_1\}<\alpha_R-1/20.
\end{equation}
By~\eqref{b:init}, $q\le s_R-2\alpha_B\le1-2\alpha_B
<\alpha_R-1/20$, since $\alpha+\alpha_B\ge3\alpha/2>21/20$.
If $q\ge0$, then $s_R\ge2\alpha_B$ and
$\lambda_1\le1-s_R\le1-2\alpha_B$, as required.

Suppose that $q<0$. Then $w_R>2$, so only case~(i) is possible
at each $x\in S_R$ by~\eqref{eq:local-cover}.
Since $T_1\subseteq N_R(x)\setminus S_R$ by~\eqref{cond:extension},
we have $s_R+\mu_1\le1$ by~\eqref{eq:local-matching}.
Thus $\lambda_1\ge0$. Suppose for a contradiction that
$\lambda_1\ge\alpha_R-1/20$. By~\eqref{b:res1},
$k_1\ge2(\alpha_B+\lambda_1)\ge2\alpha-1/10>4/3$.

Choose $z\in K_1$ with $d_R(z)=\max_{v\in K_1}d_R(v)$.
We show that $\bar d_R(z)\le3-s_R/2$.
Suppose otherwise. Apply Lemma~\ref{lem:decomposition-output}
with $G=R[N_R(z)]$ and the colors interchanged to obtain a pair
$(K,Z)$ satisfying \eqref{cond:parts}--\eqref{cond:extension} in blue.
Write $k=\|K\|$. By Lemma~\ref{cor:neighborhood-alternatives}(i),
$k+\|Z\|\ge2\bar d_R(z)-2>4-s_R$.

If $\|Z\|>2$, Lemma~\ref{cor:neighborhood-alternatives}(ii)
provides a red clique $U\subseteq Z\setminus K$ with
$\|U\|\ge2\bar d_R(z)-4>2-s_R$.
Since $z\in T_1$, we have $S_R\cup U\subseteq N_R(z)$.
Take maximal red matchings in $S_R$ and $U\setminus S_R$.
The unmatched vertices in $S_R$ form a blue clique, so at most
$\lceil\sqrt n\rceil$ are unmatched by~\eqref{cond:parts}.
At most one vertex of $U\setminus S_R$ is unmatched.
Since there is no red $F_n$ centered at $z$, we have
$\|S_R\cup U\|\le2<s_R+\|U\|$. Choose $x\in S_R\cap U$.
Applying~\eqref{eq:local-matching} at $x$ to the matching in
$U\setminus S_R$, we obtain
$2\ge2s_R+\|U\setminus S_R\|\ge s_R+\|U\|>2$,
a contradiction.

Hence $\|Z\|\le2$.
Since $k\le\|Z\|$ and $k+\|Z\|>4-s_R\ge3$,
we have $k>1$ and $\|Z\|>3/2$.
By~\eqref{cond:parts}, $|K\cap S_R|\le2\lceil\sqrt n\rceil$,
since each vertex in $K\cap S_R$ has fewer than
$\lceil\sqrt n\rceil$ neighbors of each color in $K\cap S_R$.
Since $K\subseteq N_R(z)$ and $d_R(z,T_1)\le |M_1|+\lceil\sqrt n\rceil$ by Lemma~\ref{lem:decomposition-output},
we have $\|K\cap W_R\|\le\mu_1$.
By~\eqref{b:init} and our assumption that $\lambda_1\ge\alpha_R-1/20$,
\[
2+\alpha_B-w_R+\mu_1\le1-\alpha_B-\lambda_1\le1-\alpha+1/20<1/3.
\]
Since $d_R(v,W_R)\ge |W_R|-\lceil\sqrt n\rceil$ for every $v\in S_R$,
it follows from~\eqref{eq:degree-range} that
\[
\frac{d_R(v,K)}n\le2+\alpha_B-w_R+\mu_1+o(1)<1/3.
\]
Set $Y=S_R\setminus Z$.
Since $K\subseteq Z$ and $\|K\cap S_R\|=0$,
we have
\[
\|Y\|\ge s_R+k-\|Z\|>2(2-\|Z\|).
\]
For every $v\in Y$, we have
$d_B(v,Z)/n\ge d_B(v,K)/n>k/2>2-\|Z\|$.
Since $k>1$, case~(ii) holds in blue at every vertex of $K$.
By Lemma~\ref{lem:external-neighbors}(ii) in blue with $W=Z$, we have $N_B(x)\cap Y\subseteq Q_x$ for every $x\in K$.
Counting blue edges between $K$ and $Y$ and using~\eqref{eq:local-cover}, we obtain
\[
\frac{kn}{2}|Y|\le e_B(K,Y)\le\sum_{x\in K}|Q_x|\le |K|(2n-|Z|+2\lceil\sqrt n\rceil).
\]
Dividing by $n^2$ and taking limits, we obtain $\|Y\|\le2(2-\|Z\|)$, a contradiction.

Thus $\bar d_R(z)\le3-s_R/2$. Set $h=\max\{\alpha_R,\alpha-1+s_R/2\}$.
Since $\alpha_R\ge\alpha-s_R$, we have $3h\ge\alpha_R+2(\alpha-1+s_R/2)\ge3\alpha-2>0$.
By the choice of $z$ and~\eqref{eq:degree-range},
$\min_{v\in K_1}d_B(v)=d_B(z)\ge(2+h-o(1))n$.

As $k_1>1$, we may apply Lemma~\ref{b:steps}(i) in blue
to $(K_1,Z_1)$ with $X=K_1$.
At each step choose $u_i$ to maximize the number $|X_i|$ of newly
covered vertices. Then $|X_1|\ge\cdots\ge|X_m|$.
By~\eqref{eq:local-cover}, each step covers at most
$(2-z_1+o(1))n$ vertices. Since $z_1\ge k_1>4/3$, we have $m\ge3$.
Taking a subsequence with $m$ fixed, we obtain
$\|X_m\|\le\min\{k_1/3,2-z_1\}$.
All edges between $K_1$ and $S_R$ are red, so
$S_R\subseteq N_R(u_m)\setminus F$.
A maximal red matching in $S_R$ covers all but at most
$\lceil\sqrt n\rceil$ vertices. Hence, by Lemma~\ref{b:steps}(i),
$k_1-\|X_m\|+2h+s_R\le2$.
Using $\|X_m\|\le\min\{k_1/3,2-z_1\}$ and
$h=\max\{\alpha_R,\alpha-1+s_R/2\}$, we obtain
\[
k_1+z_1+2\alpha_R+s_R\le4
\qquad\text{and}\qquad
\frac{k_1}{3}+\alpha+s_R\le2.
\]
Together with~\eqref{b:res1} and~\eqref{b:init},
these inequalities imply
\[
2\alpha+2(\alpha_B+\lambda_1)-2
\le s_R\le
2-\alpha-\frac23(\alpha_B+\lambda_1).
\]
Since $\lambda_1\ge\alpha_R-1/20$, we have
$17\alpha-2/5\le9\alpha+8(\alpha_B+\lambda_1)\le12$,
contrary to $\alpha>73/100$.
This proves~\eqref{eq:slack}.
In particular, $\alpha_R>0$, so \eqref{b:cross}
and~\eqref{b:common} apply.

\smallskip
\noindent\emph{Step 2. Upper bounds on $p$ and $p'$.}
We prove that
\begin{equation}\label{b:both}
 p\le\max\{q,\lambda_1\},\qquad p'\le\max\{q',\lambda_2\}.
\end{equation}

We first show that for every $y\in S_B$, $\bar d_B(y,V_1)<2\alpha_B$.
In case~(ii), apply Lemma~\ref{lem:external-neighbors}(i) in blue
with $Y=V_1$ to obtain
$\bar d_B(y,V_1)\le q'\le1-\alpha_R<2\alpha_B$.
In case~(i), suppose that $\bar d_B(y,V_1)\ge2\alpha_B$.
A maximum matching in the blue clique $N_B(y)\cap V_1$ has
normalized size at least $\alpha_B$, so $s_B+\alpha_B\le1$
by~\eqref{eq:local-matching} in blue. But
$w_B+2\alpha_B\le\bar d_B(y)\le2+\alpha_B$,
since $W_B\cap V_1=\varnothing$ and $d_B(y,W_B)\ge|W_B|-\lceil\sqrt n\rceil$.
Thus $s_B+\alpha_B\ge2\alpha$ by~\eqref{b:init}, a contradiction.

For $x\in S_R$, we have $\bar d_R(x,V_2)\le\max\{2\lambda_1,q\}<2\alpha_R$.
Indeed, in case~(i), add a maximum matching in the red clique
$N_R(x)\cap V_2$ to $M_1$ and apply~\eqref{eq:local-matching}.
In case~(ii), apply Lemma~\ref{lem:external-neighbors}(i) with $Y=V_2$.
The strict inequality follows from~\eqref{eq:slack}.

Now suppose that case~(i) holds at $x\in S_R$.
Take a maximal red matching $D$ between $N_R(x)\cap S_B$ and $V_1$.
Since $M_1\cup D$ is a red matching in $N_R(x)\setminus S_R$,
we have $\|D\|\le\lambda_1$ by~\eqref{eq:local-matching}.
Suppose that along a subsequence $D$ leaves some $y\in N_R(x)\cap S_B$ uncovered.
By maximality, $d_R(y,V_1)\le |D|$.
Thus, by~\eqref{b:res1},
\[
\|D\|\ge\bar d_R(y,V_1)=\|V_1\|-\bar d_B(y,V_1)>2\lambda_1\ge\|D\|,
\]
a contradiction.
Hence $D$ covers $N_R(x)\cap S_B$ for all sufficiently large $n$, so $\bar d_R(x,S_B)\le\lambda_1$.
The same argument in blue, using $M_2$, $V_2$ and
$\bar d_R(x,V_2)<2\alpha_R$, shows that
$\bar d_B(y,S_R)\le\lambda_2$ in case~(i) at $y\in S_B$.

Suppose next that case~(ii) holds at $x\in S_R$.
For every $y\in S_B$, we have $d_B(y,W_B)\ge |W_B|-\lceil\sqrt n\rceil$.
Since $W_R\cap W_B=\varnothing$, it follows from~\eqref{eq:degree-range} and the bounds $w_R\ge1+2\alpha_B$ and $w_B\ge1+\alpha_R$ that
\[
\begin{aligned}
d_R(y,W_R)
&=|W_R|-d_B(y,W_R)\\
&\ge |W_R|+d_B(y,W_B)-d_B(u)\\
&\ge |W_R|+|W_B|-\lceil\sqrt n\rceil-d_B(u)\\
&\ge(\alpha-o(1))n.
\end{aligned}
\]
Since $\alpha>q$, Lemma~\ref{lem:external-neighbors}(ii) with $Y=S_B$ gives $\bar d_R(x,S_B)\le q$.
Hence $p\le\max\{q,\lambda_1\}<\alpha_R$ by~\eqref{eq:slack}.
For every $x\in S_R$, we now have
$d_B(x,W_B)\ge |S_B|-\max_{z\in S_R}d_R(z,S_B)\ge(s_B-p-o(1))n$, where $s_B-p>q'$ since $s_B\ge q'+2\alpha_R$.
Thus Lemma~\ref{lem:external-neighbors}(ii) applies in blue with
$Y=S_R$ whenever case~(ii) holds at $y\in S_B$.
Combining the two cases, we obtain
\begin{equation}\label{eq:blue-cases}
\begin{aligned}
\text{in case~(i)}  &\quad \bar d_B(y,S_R)\le\lambda_2,\\
\text{in case~(ii)} &\quad \bar d_B(y,S_R)\le q'
\quad\text{and}\quad N_B(y)\cap S_R\subseteq Q_y\setminus W_B,
\end{aligned}
\end{equation}
for every $y\in S_B$.
Thus $p'\le\max\{q',\lambda_2\}$, which
completes the proof of~\eqref{b:both}.

\smallskip
\noindent\emph{Step 3. Lower bounds on $p$ and $p'$.}
We show that $p>q$ and $p'>q'$, so that $p\le\lambda_1$
and $p'\le\lambda_2$ by~\eqref{b:both}.
Since $p<\alpha_R\le s_B$, we have
$p'\ge s_R(1-p/s_B)\ge\min\{s_R,s_B\}-p$ by~\eqref{b:cross}.
If $s_B\le s_R$, then $p'\ge s_B-p>q'$
by~\eqref{b:init}.

Suppose that $p\le q$. If $s_B>s_R$, then
$p'\ge s_R-p\ge s_R-q\ge2\alpha_B>q'$.
Thus in either case $p'>q'$, so $p'\le\lambda_2\le1-s_B$.
In particular, $1-p'\ge s_B\ge\alpha_R$.
By~\eqref{b:cross} and $\alpha_B>1/3$,
\[
 s_B(1-p')\le(1-s_R)s_B+s_Rp
 \le1-s_R+p\le1-2\alpha_B<\frac{3-5\alpha_B}{4},
\]
contrary to~\eqref{b:common} with $t=1$.
Combining $p>q$ with \eqref{b:both}, \eqref{eq:slack}
and~\eqref{b:cross}, we obtain
\begin{equation}\label{eq:p-range}
 q<p\le\lambda_1<\alpha_R-1/20,\qquad
 \alpha_B+p\le s_R\le1-p.
\end{equation}

Suppose now that $p'\le q'$. Then $s_B>s_R$, and
by~\eqref{b:init} and~\eqref{eq:p-range},
\begin{equation}\label{b:bigD}
 s_B\ge p'+2\alpha_R\ge s_R-p+2\alpha_R\ge\alpha_B+2\alpha_R.
\end{equation}
We first show that $k_1\le1$. If $k_1>1$, apply Lemma~\ref{b:steps}(i)
in blue to $(K_1,Z_1)$ with $X=K_1$ and $h=\alpha_R$.
The degree bound follows from~\eqref{eq:degree-range}.
Since $k_1>1>2-z_1$, at least two steps are needed
by~\eqref{eq:local-cover}.
The red cliques in $F$ are disjoint from $Z_1$ and $S_R$,
and each contains at most $\lceil\sqrt n\rceil$ vertices of $S_B$
by~\eqref{cond:parts}. Thus $|F\cap S_B|=O(\sqrt n)$.
Counting vertices and using~\eqref{b:res1} and~\eqref{b:bigD},
we obtain
\[
 c\ge z_1+k_1+2\alpha_R+s_R+s_B
 \ge2+4\alpha+2\lambda_1-p>c,
\]
since $s_R-q\ge2\alpha_B$, $p\le\lambda_1$ and $3\alpha>2$.
Hence $\alpha_B+p\le k_1/2\le1/2$ by~\eqref{b:res1}.

Let $X$ be the set of vertices of $S_B$ in case~(ii) and write $\xi=\|X\|$.
For all sufficiently large $n$, every $y\in S_B\setminus X$ has $d_R(y,S_R)>|S_R|/2$.
Otherwise, along a subsequence we can choose $y\in S_B\setminus X$ with $d_B(y,S_R)\ge |S_R|/2$.
Then $s_R/2\le\bar d_B(y,S_R)\le\lambda_2\le1-s_B\le3/2-2\alpha<s_R/2$ by \eqref{eq:blue-cases}, \eqref{b:bigD} and $\alpha_B\le1/2$, a contradiction.
Counting red edges between $S_R$ and $S_B\setminus X$,
we obtain $(s_B-\xi)s_R/2\le s_Rp$. Hence
\begin{equation}\label{eq:xi}
 \xi\ge s_B-2p\ge2\alpha+\alpha_B-1>3(1-\alpha),
\end{equation}
where we used~\eqref{b:bigD}, $\alpha_B+p\le1/2$ and
$5\alpha+\alpha_B\ge11\alpha/2>4$.

Apply Lemma~\ref{b:steps} in blue to $(S_B,W_B)$ with $X$ and $h=\alpha_R$, choosing the centers as in part~(ii).
Let $m$ be the number of steps in this covering of $X$.
Suppose that $m\le3$ for infinitely many $n$.
For these $n$, \eqref{eq:blue-cases} and Lemma~\ref{b:steps}(ii) give
\[
e_B(X,S_R)\le\sum_{y\in X}|Q_y\setminus W_B|
\le |X|\left(2n-|W_B|+2\lceil\sqrt n\rceil-\frac{|X|}{3}\right).
\]
Dividing by $n^2$ and taking limits along this subsequence, we obtain $\bar e_B(X,S_R)\le\xi(q'-\xi/3)$.
Since $\xi>1/2\ge\alpha_B+p$ and $\bar e_R(X,S_R)\le s_Rp$, we have
\[
\begin{aligned}
\alpha_B&\le(\alpha_B+p)(1-p/\xi)\le s_R(1-p/\xi)
\le\frac{\bar e_B(X,S_R)}{\xi}\\
&\le q'-\frac{\xi}{3}\le1-\alpha_R-\frac{\xi}{3}<\alpha_B,
\end{aligned}
\]
where the last inequality follows from~\eqref{eq:xi}.
Hence $m\ge4$ for all sufficiently large $n$.

By Lemma~\ref{b:steps}(i), $|F|\ge |X|+4\alpha_R n-o(n)$, so $\|F\|\ge\xi+4\alpha_R$.
The set $F$ is disjoint from $W_B$ and, by~\eqref{eq:blue-cases},
from $S_R$. Each red clique in $F$ contains at most one vertex
of the blue clique $V_1$, so $|F\cap V_1|\le m=O(1)$.
By~\eqref{b:init} and~\eqref{eq:xi}, $w_B+\xi\ge w_B+s_B-2p\ge2+2\alpha_R-2p$, while~\eqref{b:res1} and~\eqref{eq:p-range} give $s_R+\|V_1\|\ge3(\alpha_B+p)$.
Counting vertices again, we obtain
\[
 c\ge w_B+\xi+4\alpha_R+s_R+\|V_1\|
  \ge2+6\alpha_R-2p+3(\alpha_B+p)
   \ge1/2+6\alpha>c,
\]
where we used $\alpha_B\le1/2$.
This proves $p'>q'$.

\smallskip
\noindent\emph{Step 4. Applying the covering estimates.}
Since $p\le\lambda_1$ and $p'\le\lambda_2$, it follows
from~\eqref{b:res1} that
\begin{equation}\label{eq:residual-pairs}
\begin{aligned}
 k_1&\ge2(\alpha_B+p), & k_1+z_1&\ge2+2(p-q),\\
 k_2&\ge2(\alpha_R+p'), & k_2+z_2&\ge2+2(p'-q').
\end{aligned}
\end{equation}
We verify the size conditions of
Lemma~\ref{b:opposite} with $\beta=2+\alpha_B$.
By~\eqref{b:cross}, both $p-q$ and $p'-q'$ are at most $\alpha_B$.
We show that $2(p-q+p'-q')>1+\alpha_B$.
Since $q+q'\le s_R+s_B-2\alpha$ by~\eqref{b:init},
it suffices to prove $2(s_R+s_B-p-p')<3\alpha-1+\alpha_R$.

Recall that $s_B+p'\le1$ and $p'\ge\min\{s_R,s_B\}-p$.
If $s_B\le s_R$, then $2s_B\le1+p$.
Otherwise $p'\ge s_R-p\ge\alpha_B$, so $2s_B\le2-2\alpha_B$.
In either case, $2s_B<1+\alpha_R$.
Also, $s_B(s_R-p')\le s_Rp\le p(1-p)$ by
\eqref{b:cross} and~\eqref{eq:p-range}.
To bound the last term, note that
\[
 2p(1-p)<(1.14+p)(p+0.05)<(1.09+\alpha_R)(p+0.05).
\]
The quadratic $3p^2-0.81p+0.057$ has negative discriminant,
which proves the first inequality. The second follows from $p+0.05<\alpha_R$.
Since $s_B\ge\alpha_R>p+0.05$ and $2s_B<1+\alpha_R$,
we obtain
\[
\begin{aligned}
2s_B(s_R+s_B-p-p'-0.05)
&\le 2s_B(s_B-p-0.05)+2p(1-p)\\
&<(1.09+\alpha_R)(s_B-p-0.05)
 +(1.09+\alpha_R)(p+0.05)\\
&=(1.09+\alpha_R)s_B.
\end{aligned}
\]
Dividing by $s_B$, we obtain
\[
2(s_R+s_B-p-p')<1.19+\alpha_R
<3\alpha-1+\alpha_R.
\]
Thus $2(p-q+p'-q')>1+\alpha_B$.
Since $\max\{p-q,p'-q'\}\le\alpha_B$ by~\eqref{b:cross},
we have $2\min\{p-q,p'-q'\}>1-\alpha_B$.
By~\eqref{eq:residual-pairs},
\begin{equation}\label{eq:opposite-sizes}
 k_1+z_1+k_2+z_2>5+\alpha_B,\qquad
 \min\{k_1+z_1,k_2+z_2\}>3-\alpha_B.
\end{equation}

We choose $i\in\{1,2\}$ and $A$ such that $k_i>1$ and
$\|A\|>1-\alpha$. If $k_1>1$, take $i=1$ and $A=S_R$,
since $s_R\ge\alpha_B>1-\alpha$.
Otherwise $\alpha/2\le\alpha_B+p\le1/2$ by~\eqref{eq:residual-pairs}.
Since $s_B\ge\alpha_R>p$, we have $p'\ge s_R(1-p/s_B)\ge s_R(1-p/\alpha_R)$.
Using $s_R\ge\alpha_B+p$ and $\alpha>73/100$, we obtain
\[
\alpha_Rp'\ge(\alpha_B+p)(\alpha_R-p)
\ge\frac{\alpha}{2}\left(\alpha-\frac12\right)
>\frac1{12}.
\]
By the arithmetic--geometric mean inequality,
$\alpha_R+p'>1/2$ and $3\alpha_R+p'>1$.
Hence $k_2>1$ by~\eqref{eq:residual-pairs} and
$s_B\ge3\alpha_R+p'-\alpha>1-\alpha$ by~\eqref{b:cross}.
Take $i=2$ and $A=S_B$.

Let $j=3-i$. If $i=1$, interchange the colors for the rest of
the proof of this claim, keeping $\alpha_R$ and $\alpha_B$ fixed.
Then $(K_i,Z_i)$ and $(K_j,Z_j)$ satisfy
\eqref{cond:parts}--\eqref{cond:extension} in red and blue,
respectively, with $Z_i\cap Z_j=\varnothing$.
Moreover, $A$ satisfies \eqref{cond:parts} in blue,
$A\cap Z_j=\varnothing$, and all edges between $A$ and $K_i$ are blue.

By \eqref{eq:degree-range} and~\eqref{eq:opposite-sizes},
Lemma~\ref{b:opposite} with $\beta=2+\alpha_B$ implies
$N_R(x)\cap K_j\subseteq Q_x$ for every $x\in K_i$.
Apply Lemma~\ref{b:steps}(i) to $(K_i,Z_i)$ with $X=K_i$
and $h=\alpha_R$. Since $k_i>1>2-z_i$, we have $m\ge2$.
For every center $u_\ell$, all red neighbors in $K_j$ belong
to $Q_{u_\ell}$ and all edges to $A$ are blue.
Hence $F\cap(K_j\cup A)=\varnothing$.
Since $X_m$ and $N_R(u_m)\cap K_j$ are disjoint subsets of $Q_{u_m}$,
we have $\|X_m\|+\bar d_R(u_m,K_j)\le2-z_i$ by~\eqref{eq:local-cover}.

Take maximal blue matchings in $A$ and $N_B(u_m)\cap K_j$.
These disjoint subsets of $N_B(u_m)\setminus F$ have at most
$2\lceil\sqrt n\rceil$ unmatched vertices in total by~\eqref{cond:parts}.
By Lemma~\ref{b:steps}(i),
\[
 2\ge k_i-\|X_m\|+\alpha_R+\|A\|+k_j-\bar d_R(u_m,K_j)
 \ge k_i+z_i+k_j+\|A\|+\alpha_R-2.
\]
Since $z_j\le\|T_j\|\le2$ by Lemma~\ref{cor:neighborhood-alternatives}(i),
we conclude from~\eqref{eq:opposite-sizes} that
\[
 4\ge k_i+z_i+k_j+\|A\|+\alpha_R
 >3+\alpha_B+1-\alpha+\alpha_R=4,
\]
a contradiction.
\end{proof}

\begin{claim}\label{clm:minimum}
Let $v\in S_R$ with $d_R(v)=\min_{x\in S_R}d_R(x)$.
Then $\bar d_R(v)\le2$.
\end{claim}

\begin{proof}[Proof of Claim~\ref{clm:minimum}]
Suppose that $\bar d_R(v)=2+h$ for some $h>0$.
By~\eqref{eq:degree-range}, $d_R(v)\ge d_R(u)$, so $h\ge\alpha_R$.
Since $s_R>1$ by Claim~\ref{clm:small-core}, case~(ii) holds
in red at every $x\in S_R$.
Set $a=2n-|W_R|+2\lceil\sqrt n\rceil$.
Since $0\le |Q_x|\le a$ by~\eqref{eq:local-cover} and $a/n\to q$,
we have $q\ge0$. Combining $h\ge\alpha_R$ and $q\le1-\alpha_B$
with~\eqref{b:init}, we obtain
\begin{equation}\label{eq:red-parameters}
 \alpha_B+h\ge\alpha,\qquad 0\le q\le1-\alpha_B,\qquad
 s_R\ge2\alpha_B+q.
\end{equation}

\smallskip
\noindent\emph{Step 1. Covering $S_R$.}
Apply Lemma~\ref{b:steps} in red with $X=S_R$.
We show that every choice of $u_1,\ldots,u_m$ covers $S_R$
in at most four steps. Otherwise, take a subsequence with $m\ge5$ fixed.
Since $X_m\subseteq Q_{u_m}$, we have $\|X_m\|\le q$.
Taking the empty matching in Lemma~\ref{b:steps}(i)
and using~\eqref{eq:red-parameters}, we obtain
\[
 2\ge s_R-\|X_m\|+(m-1)h\ge s_R-q+4h\ge2\alpha_B+4h.
\]
Hence $h\le(1-\alpha_B)/2<\alpha$.

Now $\bar d_B(v)=c-\bar d_R(v)=2+\alpha-h$.
Apply Lemma~\ref{lem:decomposition-output} with $G=B[N_B(v)]$.
By \eqref{cond:parts}--\eqref{cond:extension} in red,
$d_B(v,W_R)\le\lceil\sqrt n\rceil$.
Delete the vertices of $W_R$ from both sets of the resulting pair
and denote the remaining sets by $S_R'$ and $W_R'$.
The pair $(S_R',W_R')$ still satisfies
\eqref{cond:parts}--\eqref{cond:extension} in red.
Write $s_R'=\|S_R'\|$ and $w_R'=\|W_R'\|$.
Since only $O(\sqrt n)$ vertices were deleted,
Lemma~\ref{cor:neighborhood-alternatives}(i), applied before deletion,
implies $s_R'\ge\alpha-h>0$ and $s_R'+w_R'\ge2+2(\alpha-h)$.
By~\eqref{cond:parts} in red, each blue clique $B_i$ in $F$
contains at most $\lceil\sqrt n\rceil$ vertices of $S_R'$.
Hence $|F\cap S_R'|\le m\lceil\sqrt n\rceil=o(n)$.
Since $W_R\cap(F\cup S_R')=\varnothing$,
Lemma~\ref{b:steps}(i) implies
$c\ge w_R+\|F\|+s_R'\ge w_R+s_R+5h+s_R'$.
By~\eqref{b:init}, $s_R'\le c-(2+2\alpha_B)-5h=2+\alpha-2\alpha_B-5h$.
Using~\eqref{eq:red-parameters}, we deduce that
\begin{equation}\label{eq:wide-red-pair}
 w_R'\ge2+2(\alpha-h)-s_R'
 \ge2\alpha_B+\alpha+3h\ge3\alpha+h>2.
\end{equation}

Thus case~(i) holds at every $z\in S_R'$ by~\eqref{eq:local-cover}.
Let $G=R[W_R'\setminus S_R']$.
Since $V(G)\subseteq N_R(z)\setminus S_R'$ for every $z\in S_R'$, applying~\eqref{eq:local-matching} to a maximum matching in $G$ yields $\bar\nu(G)\le1-s_R'$.
Apply Lemma~\ref{lem:decomposition-output} to $G$ with the colors interchanged to obtain a pair $(S_B',W_B')$ satisfying \eqref{cond:parts}--\eqref{cond:extension} in blue.
Write $s_B'=\|S_B'\|$ and $w_B'=\|W_B'\|$.
By Lemma~\ref{lem:decomposition-output} and the bound on $\bar\nu(G)$, we have
\[
 s_B'+w_B'\ge 2(w_R'-s_R'-\bar\nu(G))\ge 2(w_R'-1).
\]
Since $w_B'\le w_R'-s_R'$, it follows that $s_B'\ge w_R'+s_R'-2\ge 2(\alpha-h)$.
To verify the size conditions in Lemma~\ref{b:opposite},
we use \eqref{eq:red-parameters} and~\eqref{eq:wide-red-pair} to obtain
\[
 2(w_R'-1)-(3-\alpha_B)
 \ge5(\alpha_B+h)+2\alpha+h-5\ge7\alpha+h-5>0.
\]
Thus $s_B'+w_B'>3-\alpha_B$.
Since $s_R+w_R\ge2+2\alpha_B>3-\alpha_B$ by~\eqref{b:init},
we also have $s_R+w_R+s_B'+w_B'>5+\alpha_B$.
Moreover, $S_B'\subseteq W_B'\subseteq W_R'\setminus S_R'$ and $W_R\cap W_R'=\varnothing$.
By~\eqref{eq:degree-range}, we may apply Lemma~\ref{b:opposite}
with $\beta=2+\alpha_B$. Hence $N_R(u_i)\cap S_B'\subseteq Q_{u_i}$
for every $i$, so $F\cap S_B'=\varnothing$.
Counting the vertices of $W_R$, $F$, $S_R'$ and $S_B'$
and using~\eqref{eq:red-parameters}, we obtain
\[
\begin{aligned}
 c&\ge w_R+s_R+5h+s_R'+s_B'\\
  &\ge2+2\alpha_B+5h+3(\alpha-h)\ge2+5\alpha>c,
\end{aligned}
\]
a contradiction. Thus every covering of $S_R$ obtained by
the procedure in Lemma~\ref{b:steps} satisfies
\begin{equation}\label{eq:four-steps}
 m\le4,\qquad |S_R|\le\sum_{i=1}^m|Q_{u_i}|\le ma\le4a.
\end{equation}
Dividing by $n$ and using~\eqref{eq:red-parameters},
we obtain $2\alpha_B+q\le s_R\le4q$.
Thus $q>0$ and $2\alpha_B\le3q\le3(1-\alpha_B)$, so
$\alpha_B\le3/5$ and $\alpha_R=\alpha-\alpha_B>0$.
We may therefore use \eqref{b:cross} and~\eqref{b:common}.

\smallskip
\noindent\emph{Step 2. Construction of $X$ and $U$.}
Set $H=\{y\in S_B:d_R(y,S_R)\le a\}$.
For $x\in S_R$ and $y\in(N_R(x)\cap S_B)\setminus Q_x$, we have $y\notin W_R$ since $S_B\cap W_R=\varnothing$.
By~\eqref{eq:local-cover}, $N_R(y)\cap S_R\subseteq N_R(y)\cap W_R\subseteq Q_x$.
Thus $d_R(y,S_R)\le |Q_x|\le a$, and hence
\begin{equation}\label{eq:outside-cover}
 (N_R(x)\cap S_B)\setminus Q_x\subseteq H
 \qquad\text{for every }x\in S_R.
\end{equation}

We show that $H\ne\varnothing$ for all sufficiently large $n$.
Otherwise, take a subsequence on which $H=\varnothing$.
By~\eqref{eq:outside-cover}, $N_R(x)\cap S_B\subseteq Q_x\setminus W_R$
for every $x\in S_R$.
Choose $u_1,\ldots,u_m$ as in Lemma~\ref{b:steps}(ii) with $X=S_R$.
Since $m\le4$ by~\eqref{eq:four-steps}, we have
\[
 e_R(S_R,S_B)\le\sum_{x\in S_R}|Q_x\setminus W_R|
 \le |S_R|\left(a-\frac{|S_R|}{4}\right).
\]
Dividing by $n^2$ and using~\eqref{b:cross}, we obtain
\[
 s_B(s_R-p')\le\bar e_R(S_R,S_B)
 \le s_R(q-s_R/4)\le q^2,
\]
where the last inequality follows from $(q-s_R/2)^2\ge0$.
Since $H=\varnothing$, $a<\min_{y\in S_B}d_R(y,S_R)=|S_R|-\max_{y\in S_B}d_B(y,S_R)$.
As $a/n\to q$, we have $s_R-p'\ge q$.
Since $q>0$, we obtain $s_B\le q$. Thus
$s_R-p'\ge q\ge s_B\ge\alpha_R$.
Applying~\eqref{b:common} with $t=s_R$ and
using~\eqref{eq:red-parameters}, we obtain
\[
 \frac{3-5\alpha_B}{4}<s_B(1-p'/s_R)
 \le q-\frac{s_R}{4}\le\frac{3q-2\alpha_B}{4}
 \le\frac{3-5\alpha_B}{4},
\]
a contradiction.

For each $y\in H$, choose $A_y\subseteq N_B(y)$
as in Theorem~\ref{thm:factorcritical}
with $G=B[N_B(y)]$.
If for infinitely many $n$ there exists a vertex $y\in H$ satisfying $d_B(y,S_B\setminus A_y)\le\lceil\sqrt n\rceil$, we take the corresponding subsequence and choose one such vertex $y_0$ for each $n$.
Otherwise, for all sufficiently large $n$ there is no such vertex, and we choose any $y_0\in H$.
Write $t=\bar d_B(y_0,S_R)$.
By the definition of $H$, \eqref{b:cross} and~\eqref{eq:red-parameters},
\begin{equation}\label{eq:y0-degree}
 2\alpha_B\le s_R-q\le t\le p'\le s_B+\alpha_B-2\alpha_R.
\end{equation}
In particular, $s_B\ge\alpha_B+2\alpha_R$.
In both cases we construct $X\subseteq S_R$ and $U\subseteq W_B$ such that
\begin{equation}\label{eq:common-set}
 \|X\|>0,\qquad \|U\|\ge2\alpha_R,\qquad
 \|X\|+\|U\|\ge2\alpha,\qquad U\subseteq Q_x\quad(x\in X).
\end{equation}

\smallskip
\noindent\emph{Case 1.}
$d_B(y_0,S_B\setminus A_{y_0})\le\lceil\sqrt n\rceil$.
Here $s_B\le1$, so $w_B\ge1+2\alpha_R$ by~\eqref{b:init}.
Since $S_R\cap W_B=\varnothing$, both $N_B(y_0)\cap S_R$ and
$W_B\setminus S_B$ lie in $N_B(y_0)\setminus S_B$
by~\eqref{cond:extension}.
By~\eqref{eq:local-matching} in blue and Theorem~\ref{thm:konig},
the blue edges between these sets have a vertex cover $P$
with $\|P\|\le1-s_B$.
Set $X=(N_B(y_0)\cap S_R)\setminus P$ and
$U=(W_B\setminus S_B)\setminus P$.
All edges between $X$ and $U$ are red.
Since $\|P\|\le1-s_B$, we have
$\|U\|\ge w_B-1\ge2\alpha_R$.
By \eqref{eq:red-parameters} and~\eqref{eq:y0-degree},
\[
\begin{aligned}
\|X\|&\ge t+s_B-1\ge2\alpha+\alpha_B-1>1-\alpha_B\ge q,\\
\|X\|+\|U\|&\ge t+w_B-s_B-\|P\|
\ge t+w_B-1\ge2\alpha.
\end{aligned}
\]
Here $2\alpha+2\alpha_B\ge3\alpha>2$.
Fix $x\in X$. If $y\in U\setminus Q_x$, then
$X\subseteq N_R(y)\cap W_R\subseteq Q_x$ by~\eqref{eq:local-cover},
contrary to $|X|>a\ge |Q_x|$ for large $n$.
Thus $U\subseteq Q_x$.

\smallskip
\noindent\emph{Case 2.}
$d_B(y,S_B\setminus A_y)>\lceil\sqrt n\rceil$
for every $y\in H$.
Thus case~(ii) holds in blue at every $y\in H$.
Set $b=2n-|W_B|+2\lceil\sqrt n\rceil$.
Consider the complete bipartite graph with vertex classes
$S_R$ and $S_B$. For every $x\in S_R$, the set $Q_x\cap(S_R\cup S_B)$
covers all red edges between $S_R$ and $N_R(x)\cap S_B$.
Similarly, for every $y\in H$, the blue edges between $S_B$
and $N_B(y)\cap S_R$ can be covered by at most $b$ vertices.

Let $P$ be such a set for $y_0$, and put
$X=(N_B(y_0)\cap S_R)\setminus P$ and $U=S_B\setminus P$.
All edges between $X$ and $U$ are red.
By~\eqref{eq:y0-degree},
$t\ge s_R-q\ge2\alpha_B>1-\alpha_R\ge q'$.
Hence $s_R>q+q'$ and $\|X\|\ge t-q'>0$.
Also, $\|U\|\ge s_B-q'\ge2\alpha_R$ by~\eqref{b:init}.
Since $S_R\cap S_B=\varnothing$ and $\|P\|\le q'$, we have
\[
 \|X\|+\|U\|\ge t+s_B-\|P\|\ge t+s_B-q'\ge2\alpha>2-\alpha\ge q+q'.
\]
Since $a/n\to q$ and $b/n\to q'$, we have
$\min\{|S_R|,|X|+|U|\}>a+b$ for all sufficiently large $n$.

Fix $x\in X$ and suppose that $y\in U\setminus Q_x$.
Since $xy$ is red and $U\subseteq S_B$, we have $y\in H$
by~\eqref{eq:outside-cover}. Thus the blue edges between $S_B$
and $N_B(y)\cap S_R$ can be covered by at most $b$ vertices.
Moreover, $d_R(x,S_B)+d_R(y,S_R)\ge |U|+|X|>a+b$.
Lemma~\ref{lem:reflection-output}(i) now implies $y\in Q_x$,
a contradiction. Hence $U\subseteq Q_x$ for every $x\in X$.

\smallskip
We have proved~\eqref{eq:common-set} in both cases.
Cover $S_R$ as in Lemma~\ref{b:steps}, choosing an uncovered vertex of $X$ as the center whenever possible.
For each such center $x$, we have $U\subseteq Q_x$ by~\eqref{eq:common-set} and $X\cap U=\varnothing$, so $|Q_x\cap X|\le a-|U|$.
The sets $Q_{u_i}$ with $u_i\in X$ cover $X$.
Thus, by~\eqref{eq:four-steps}, $|X|\le m(a-|U|)\le4(a-|U|)$.
Dividing by $n$ and taking limits, we obtain
$\|X\|\le4(q-\|U\|)$.
By \eqref{eq:red-parameters} and~\eqref{eq:common-set},
\[
2\alpha\le\|X\|+\|U\|
\le4q-3\|U\|
\le4(1-\alpha_B)-6\alpha_R
=4-4\alpha-2\alpha_R<2\alpha,
\]
a contradiction.
\end{proof}

Choose $v\in S_R$ with $d_R(v)=\min_{x\in S_R}d_R(x)$.
Let $U_1=N_B(u)$ and $U_2=N_B(v)$.
By~\eqref{eq:degree-range} and Claim~\ref{clm:minimum}, $\|U_1\|\ge\|U_2\|=c-\bar d_R(v)\ge2+\alpha$.

Set $(S_1,W_1)=(S_R,W_R)$ and apply Lemma~\ref{lem:decomposition-output} to $B[U_2]$ to obtain $(S_2,W_2)$.
Both pairs satisfy \eqref{cond:parts}--\eqref{cond:extension} in red.
For $i=1,2$, let $A_i$ be the set removed from $U_i$ in Lemma~\ref{lem:decomposition-output}, so $W_i=U_i\setminus A_i$.
Write $s_i=\|S_i\|$ and $w_i=\|W_i\|$.

\begin{claim}\label{clm:two-red-bases}
For $i=1,2$, $1<s_i\le w_i\le2$.
Moreover, $W_1\cap W_2=\varnothing$ for all sufficiently large $n$.
\end{claim}

\begin{proof}[Proof of Claim~\ref{clm:two-red-bases}]
By Claim~\ref{clm:small-core}, $s_1>1$.
Thus \eqref{eq:local-matching} rules out case~(i) of Lemma~\ref{lem:local-matching-covering} in red on $S_1$, and \eqref{eq:local-cover} gives $w_1\le2$.
By Lemma~\ref{cor:neighborhood-alternatives}(i) at $u$ and $v$, we have $w_i\ge1+\alpha$ and $s_i+w_i\ge2+2\alpha$ for $i=1,2$.
Let $T$ be the part of $S_1$ containing $v$.
Since $W_2\subseteq N_B(v)$, we have $W_1\cap W_2\subseteq T$ by~\eqref{cond:parts}--\eqref{cond:extension}.
Hence $|W_1\cap W_2|\le |T|\le\lceil\sqrt n\rceil$.

Suppose that $w_2>2$.
By Lemma~\ref{cor:neighborhood-alternatives}(ii), there is a blue
clique $U_0\subseteq W_2\setminus S_2$ with
$\|U_0\|\ge2\bar d_B(v)-4\ge2\alpha$.
Set $U=U_0\setminus W_1$. Then $\|U\|=\|U_0\|\ge2\alpha>1$,
and $(U,U)$ satisfies \eqref{cond:parts}--\eqref{cond:extension}
in blue with singleton parts.
Since $s_1>1$ and $\|U\|>1$, \eqref{eq:local-matching}
rules out case~(i) in red on $S_1$ and in blue on $U$.
As $W_1\cap U=\varnothing$, we may restrict the covers to
$S_1\cup U$ and apply Lemma~\ref{lem:reflection-output}(ii)
to the complete bipartite graph with vertex classes $S_1$ and $U$.
Using the two bounds from~\eqref{eq:local-cover}, we obtain
$\min\{|S_1|,|U|\}\le4n-|W_1|-|U|+4\lceil\sqrt n\rceil$.
Dividing by $n$ and taking limits, we obtain
\[
 4\ge w_1+\|U\|+\min\{s_1,\|U\|\}>2+3\alpha>4,
\]
a contradiction.

Thus $w_2\le2$ and $s_2\ge2+2\alpha-w_2\ge2\alpha>1$.
Suppose that $W_1\cap W_2\ne\varnothing$ for infinitely many $n$.
For each such $n$, choose $z\in W_1\cap W_2$.
By \eqref{cond:parts}--\eqref{cond:extension}, all edges from $z$ to $W_1\setminus T$ are red and $d_R(z,S_2)\ge |S_2|-\lceil\sqrt n\rceil$.
Since $S_2\subseteq W_2$, the sets $W_1\setminus T$ and $S_2$ are disjoint.
By~\eqref{eq:deficiency}, $d_B(u)-|W_1|=|A_1|\le\nu(B[U_1])\le n-1$.
Thus by~\eqref{eq:degree-range},
\[
|W_1|+|S_2|-2\lceil\sqrt n\rceil\le d_R(z)\le d_B(u)\le |W_1|+n-1.
\]
Hence $|S_2|\le n-1+2\lceil\sqrt n\rceil$.
Dividing by $n$ and taking limits along this subsequence, we obtain $s_2\le1$, contradicting $s_2>1$.
\end{proof}

We now return to the proof of Theorem~\ref{thm:main}.

\smallskip
\noindent\emph{Step 1. A bound on $d_R(v)$.}
We first strengthen $\bar d_R(v)\le2$ to $d_R(v)\le2n$.
For $i=1,2$, write $m_i=|W_i|$ and let $t_i$ be the number of components of $B[W_i]$.
Since $m_i=|U_i|-|A_i|$ and $\nu(B[U_i])\le n-1$, \eqref{eq:deficiency} gives
\begin{equation}\label{eq:finite-components}
m_i+t_i=2(|U_i|-\nu(B[U_i]))\ge2(|U_i|-n+1).
\end{equation}
Choose one vertex from each component of $B[W_i]$ of order at most $\lceil\sqrt n\rceil$ to form $L_i\subseteq S_i$.
All edges between distinct components are red, so $L_i$ is a red clique.
Since there are only $O(\sqrt n)$ larger components, $t_i-|L_i|=O(\sqrt n)$.
Using~\eqref{eq:finite-components}, $\|U_i\|\ge2+\alpha$ and the bound $w_i\le2$ from Claim~\ref{clm:two-red-bases}, we obtain
\[
w_i+\|L_i\|\ge2+2\alpha,\qquad \|L_i\|\ge2\alpha>1.
\]

For $x\in L_i$ and any red matching $M$ in $N_R(x)$, we claim that
\begin{equation}\label{eq:outside-matching}
d_R(x,W_i)+|V(M)\setminus W_i|\le2n-1.
\end{equation}
Discard the edges of $M$ inside $W_i$, keeping all vertices of $V(M)\setminus W_i$ covered.
Match the uncovered red neighbors of $x$ in $W_i\setminus L_i$ one by one to unused vertices of $L_i\setminus\{x\}$.
At each step the red matching in $N_R(x)$ has at most $n-1$ edges, each using at most one vertex of $L_i$.
Thus at least $|L_i|-n>1$ vertices of $L_i\setminus\{x\}$ are available.
Since $L_i$ meets each component of $B[W_i]$ in at most one vertex, every vertex of $W_i\setminus L_i$ has at most one blue neighbor in $L_i$.
Pair the remaining vertices of $L_i\setminus\{x\}$ within the clique.
The resulting matching covers $V(M)\setminus W_i$ and all but at most one vertex of $N_R(x)\cap W_i$.
Since it covers at most $2(n-1)$ vertices, \eqref{eq:outside-matching} follows.

Take a maximal red matching between $L_1$ and the vertices outside $W_1\cup L_2$.
Since $w_1+\|L_1\|+\|L_2\|\ge2+4\alpha>c$, we have $\lceil cn\rceil-m_1-|L_2|<|L_1|$ for large $n$, so some $x\in L_1$ is unmatched.
By maximality, every red neighbor of $x$ outside $W_1\cup L_2$ is matched into $L_1\setminus\{x\}\subseteq N_R(x)$.
Keep only these edges and pair the vertices of $N_R(x)\cap L_2$ within $L_2$.
This gives a red matching $M$ in $N_R(x)$ covering all but at most one vertex of $N_R(x)\setminus W_1$.
Since $x\in S_R$, the choice of $v$ and~\eqref{eq:outside-matching} give
\[
d_R(v)\le d_R(x)\le d_R(x,W_1)+|V(M)\setminus W_1|+1\le2n.
\]

\smallskip
\noindent\emph{Step 2. Partitioning the remaining vertices.}
For $i=1,2$, we have $|U_i|\ge|U_2|=d_B(v)\ge cn-1-d_R(v)\ge(1+\sqrt3)n-1$ by~\eqref{eq:degree-range}.
Hence $m_i\ge(m_i+t_i)/2\ge\sqrt3 n$ by~\eqref{eq:finite-components}.
Let $C_i\subseteq L_i$ be the set of isolated vertices of $B[W_i]$ and write $c_i=|C_i|$.
All other components have odd order at least three, so $m_i\ge c_i+3(t_i-c_i)$ and
\[
c_i\ge(3t_i-m_i)/2\ge3\sqrt3 n-2m_i.
\]
Since $3\sqrt3-2m_i/n\to3\sqrt3-2w_i\ge3\sqrt3-4>1$, we have $c_i>n$ for large $n$.

For $z\in C_i$, we have $d_R(z,W_i)=m_i-1$.
Thus by~\eqref{eq:outside-matching}, any red matching in $N_R(z)$ covers at most $2n-m_i$ vertices outside $W_i$.
Taking the empty matching gives $m_i\le2n$.

Suppose that there is a vertex $y\notin W_1\cup W_2$ with $d_B(y,C_i)\ge n$ for $i=1,2$.
Since there is no blue $F_n$ centered at $y$, the blue bipartite graph between $N_B(y)\cap C_1$ and $N_B(y)\cap C_2$ has matching number at most $n-1$.
By Theorem~\ref{thm:konig}, this graph has a vertex cover $P$ with $|P|\le n-1$.
Set $D_i=(N_B(y)\cap C_i)\setminus P$ for $i=1,2$.
Since $|P|<n$ and $C_1\cap C_2=\varnothing$, both sets are nonempty and $|D_1|+|D_2|\ge2n-|P|\ge n+1$.

Choose $j$ with $|D_j|>n/2$, let $i=3-j$ and take $z\in D_i$.
All edges between $D_1$ and $D_2$ are red, so $D_j\subseteq N_R(z)\setminus W_i$.
Pairing the vertices of $D_j$ within the red clique $C_j$ gives a red matching in $N_R(z)$ covering at least $|D_j|-1$ vertices outside $W_i$.
Thus by~\eqref{eq:outside-matching}, for large $n$ we have
\[
n/2<|D_j|\le2n-m_i+1\le(2-\sqrt3)n+1<n/2,
\]
a contradiction.

We can therefore partition the vertices outside $W_1\cup W_2$ into two sets $P_1$ and $P_2$ such that $d_B(y,C_i)\le n-1$ for every $y\in P_i$, $i=1,2$.
Since the four sets partition the vertex set, choose $i$ with $m_i+|P_i|\ge cn/2$.
For every $y\in P_i$, we have $d_R(y,C_i)=c_i-d_B(y,C_i)\ge c_i-n+1$.
Since $m_i\le2n$, we have $c_i+m_i\ge3\sqrt3 n-m_i\ge(3\sqrt3-2)n>3n$.

We claim that $d_R(z,P_i)\le2n-m_i$ for every $z\in C_i$.
Otherwise choose $2n-m_i+1$ vertices of $N_R(z)\cap P_i$.
Each has at least $c_i-n>2n-m_i$ red neighbors in $C_i\setminus\{z\}$.
Match the chosen vertices one by one to unused red neighbors in this set.
Since $C_i\setminus\{z\}\subseteq N_R(z)$, this gives a red matching in $N_R(z)$ covering $2n-m_i+1$ vertices outside $W_i$, contrary to~\eqref{eq:outside-matching}.

\smallskip
\noindent\emph{Step 3. Completion of the proof.}
Counting red edges between $C_i$ and $P_i$ gives
\[
|P_i|(c_i-n+1)\le e_R(C_i,P_i)\le c_i(2n-m_i),\qquad\text{or}\qquad
(m_i+|P_i|-2n)(c_i-n+1)\le(n-1)(2n-m_i).
\]
Since $m_i+|P_i|-2n\ge(\sqrt3-1)n/2=n/(\sqrt3+1)$ and $m_i\le2n$, we obtain
\[
3\sqrt3 n-2m_i-n\le c_i-n<c_i-n+1\le(\sqrt3+1)\frac{n-1}{n}(2n-m_i)\le(\sqrt3+1)(2n-m_i).
\]
Thus $(\sqrt3-1)m_i<(3-\sqrt3)n=\sqrt3(\sqrt3-1)n$, contradicting $m_i\ge\sqrt3 n$.
\end{proof}

	\section*{Declaration on the use of AI}

We used GPT-6 Pro in ChatGPT to obtain a computer-assisted proof of the asymptotic upper bound.
We then gave the model an analytic proof of a weaker bound and worked with it to replace the computational checks with arguments that can be verified by hand.
In Codex, we used GPT-6-Astra to check and complete intermediate steps and GPT-6.3 Astra to develop and verify the matching and counting arguments that reduced the error from $o(n)$ to $O(1)$.
We formulated the key intermediate results as lemmas and reorganized the entire proof to make the argument easier to follow.
We take full responsibility for the correctness of the proof.

\end{document}